\documentclass[11pt, reqno]{amsart}
\usepackage{format}

\author{Anton~Bernshteyn}
\email{bernshteyn@math.ucla.edu}

\author{Tamás~Kátay}
\email{katay@math.ucla.edu}

\address{\normalfont Department of Mathematics, University of California, Los Angeles, CA, USA}

\thanks{AB's research is partially supported by the NSF CAREER grant DMS-2528522 and the Sloan Research Fellowship.}
\title{\sffamily A note on the Todor\v{c}evi\'c--Vidnyánszky complexity machinery}
\begin{document}

\begin{abstract}
Building on the work of Todor\v{c}evi\'c and Vidnyánszky, we present a new formulation of their complexity machinery to provide an easy-to-use alternative for further applications.
\end{abstract}

\maketitle

\section{Introduction}\label{s.intro}

In \cite{TV_2021}, Todor\v{c}evi\'c and Vidnyánszky proved a remarkable antibasis result in descriptive combinatorics: Borel finite-colorability of Borel graphs admits no simple characterization. They did so by exhibiting a Borel family of Borel graphs in which Borel-finite-colorable graphs form a $\bs^1_2$-complete set. The first key ingredient of their approach is an abstract complexity machinery for proving $\bs^1_2$-completeness, see \cite[Theorem~1.6]{TV_2021}. The second is harnessing the combinatorics of the shift graph to provide the right input for the complexity machinery.

Since its invention, their method has been used multiple times \cite{BCGGRV24_hom_graphs, GV25_linear_equations, FSV24_hyperfinite, GH26_asymptotic_dim} (in addition to \cite{Thornton22_CSP, GV26_expander, Matos-Wiederhold26_digraph} and \cite[Chapter~5]{Kastner_25} that use the main result of \cite{TV_2021} directly via gadget reductions) to establish complexity results in descriptive combinatorics and Borel equivalence relations. These applications either closely follow \cite{TV_2021} or are based on \cite[Theorem~3.1]{FSV24_hyperfinite}, which is in turn based on \cite[Theorem~1.6]{TV_2021}.

The purpose of this paper is to provide a general, flexible, and easy-to-use reformulation of the Todor\v{c}evi\'c--Vidnyánszky complexity machinery that relies neither on \cite[Theorem~1.6]{TV_2021} nor the combinatorics of the shift graph. Instead, our source of complexity is the branch selection problem (see Section~\ref{s.prelim}). We expect that this new setup will pave the way for many more applications.

Let us state the main theorem very informally. See Theorem~\ref{t.main} for the precise statement.

\begin{highlightbox}[title={Main theorem (informal)}]
Consider a descriptive combinatorial problem for which $s$ \emph{solves} $I$ is a coanalytic condition on the codes of an instance $I$ and a candidate solution $s$. Assume that $(I_T)_{T\in\trees}$ is a family of instances parametrized by trees in a Borel way so that:
\begin{enumerate}
    \item[(A)] $T$ is ill-founded $\iff I_T$ is Borel-solvable,
    \item[(B)] given a branch of $T$, a Borel solution to $I_T$ can be produced in a Borel way.
\end{enumerate}
Then distinguishing Borel-solvable Borel families\footnotemark\ of instances from non-Borel-solvable ones is $\bs^1_2$-complete.
\end{highlightbox}
\footnotetext{In practice, the word \emph{families} can usually be omitted from this sentence since a Borel family of Borel instances typically can be turned into a single Borel instance that is Borel-solvable exactly if the original family is Borel-solvable. See Section~\ref{s.shift_graph}, where this is carried out  for vertex colorings.}

Moreover, Theorem~\ref{t.main} is stated so that it can be used to establish the complexity of distinguishing between Borel-solvability of a harder problem and non-Borel-solvability of an easier problem.

In Section~\ref{s.shift_graph}, we recover the main result of \cite{TV_2021} on Borel finite-colorability from Theorem~\ref{t.main}.

\section{Preliminaries}\label{s.prelim}


For any sets $X$, $Y$, $Z$, $A\subseteq X\times Y$, and map $f\colon X\times Y\to Z$
\begin{itemize}
    \item $\proj_1$ denotes the projection $X\times Y\to X$;
    \item $A_x=\{y\in Y:\ (x,y)\in A\}$ is the \emphd{vertical section} of $A$ at $x$;
    \item $f_x\colon Y\to Z$ is the \emphd{section map} defined by $f_x(y)=f(x,y)$ for all $x\in X$.
\end{itemize}
For a relation $R$ and a tuple $\cl x$, we write $\cl x\in R$ and $R(\cl x)$ interchangeably.

A subset $A$ of a Polish space $X$ is
\begin{itemize}
    \item \emphd{analytic} if there is closed $F\subseteq X\times \bairespace$ such that $\proj_1(F)=A$;
    \item \emphd{coanalytic} if $X\setminus A$ is analytic;
    \item $\bs^1_2$ if there is coanalytic $P\subseteq X\times\bairespace$ such that $\proj_1(P)=A$;
    \item $\bp^1_2$ if $X\setminus A$ is $\bs^1_2$;
    \item \emphd{analytic-hard} (resp.~\emphd{$\bs^1_2$-hard}) if for every analytic (resp.~$\bs^1_2$) set $B$ in a $0$-dimensional Polish space $Y$ there is a continuous map $f\colon Y\to X$ such that $f^{-1}(A)=B$;
    \item \emphd{complete analytic} (resp.~\emphd{$\bs^1_2$-complete}) if it is analytic (resp.~$\bs^1_2$) and analytic-hard (resp.~$\bs^1_2$-hard).
\end{itemize}
For general background on descriptive set theory, we refer to \cite{KechrisDST}. Complete analytic (resp.~$\bs^1_2$-complete) sets exist in every uncountable Polish space, and they are never coanalytic (resp.~$\bp^1_2$). One can think of them as the most complex analytic (resp.~$\bs^1_2$) sets.

We write $\nat^{<\nat}$ for the set of all finite sequences of natural numbers and denote the Baire space by $\bairespace$. We write $|s|$ for the \emphd{length} of $s\in\nat^{<\nat}$ and $s^\smallfrown i$ for the sequence obtained from $s$ by appending $i\in\nat$. Sets of the form $N_s=\{x\in\bairespace:\ s\subseteq x\}$ with $s\in\nat^{<\nat}$ form the usual clopen basis of $\bairespace$. The \emphd{space of trees} is the compact subspace
\[\trees=\left\{T\in 2^{\nat^{<\nat}}:\ \forall t,s\in\nat^{<\nat}\ (s\subseteq t\text{ and }t\in T\implies s\in T)\right\}\subseteq 2^{\nat^{<\nat}}.\]
The set $[T]=\{x\in\bairespace:\ \forall n\in\nat\ (x|_n\in T)\}$ is the \emphd{body} of the tree $T\in\trees$. We let
\[\WF=\{T\in\trees:\ [T]=\emptyset\}\quad\text{and}\quad\IF=\{T\in\trees:\ [T]\neq\emptyset\},\]
and recall that $\IF$ is complete analytic in $\trees$. For $T\in\trees$, we call $\WF_T=\{s\in T:\ [T]\cap N_s=\emptyset\}$ the \emphd{well-founded part} of $T$. The \emphd{$T$-rank} of $s\in\nat^{<\nat}$ is
\[
\rho_T(s)=
\begin{cases}
\sup\{\rho_T(s^\smallfrown i)+1:\ i\in\nat\text{ and }s^\smallfrown i\in T\} & \text{if } s\in\WF_T\text{ or }s\notin T,\\
\infty & \text{otherwise}.
\end{cases}
\]
This is well-defined since $\supsetneq$ is a well-founded relation on $\WF_T$. Leaves of $T$ and all $s\notin T$ are of $T$-rank $0$ as we are taking the supremum over the empty set. The \emphd{rank} of $T\in\trees$ is
\[
\rho(T)=
\begin{cases}
\rho_T(\emptyset)+1 & \text{if } T\neq\emptyset,\\
0 & \text{if } T=\emptyset.
\end{cases}
\]
In particular, $\rho(T)=\infty$ if $T\in\IF$. We consider $\infty$ greater than any ordinal when ranks are compared. For trees $T,S\in\trees$, a map $T\to S$ that preserves strict extensions is called a \emphd{homomorphism}. For a map $h\colon\nat^{<\nat}\to\nat^{<\nat}$, we write $h\colon T\overset{\text{hom}}{\to}S$ if $h|_T$ is a homomorphism to $S$.

\begin{defi}
A \emphd{coanalytic selection problem} is a triple $(\instances,\solutions,P)$ such that:
\begin{itemize}
    \item $\instances$ and $\solutions$ are coanalytic subsets of some standard Borel spaces $X$ and $Y$ respectively. Elements of $\instances$ and $\solutions$ are called \emphd{instance codes} and \emphd{solution codes} respectively.
    \item $P$ is a coanalytic subset of $\instances\times\solutions$. We say that $y$ is a $P$\emphd{-solution} to $x$ if $(x,y)\in P$.
\end{itemize}
\end{defi}

Instances and solutions of descriptive combinatorial problems may or may not form a standard Borel space in a natural way. When they do, we can use them as their own codes. Otherwise, we need to use Borel codes for them, hence the name.

\begin{defi}
For a given coanalytic selection problem $(\instances, \solutions, P)$, a \emphd{Borel family of instances} (resp.~\emphd{solutions}) is a Borel map $f\colon Z\to\instances$ (resp.~$g\colon Z\to\solutions$) with $Z$ a standard Borel space. We may write simply \emph{Borel family} when it causes no confusion as in the following sentence. The Borel family $g\colon Z\to \solutions$ is a $P$\emphd{-solution} to the Borel family $f\colon Z\to \instances$ if $(f(z),g(z))\in P$ for all $z\in Z$.
\end{defi}


\begin{example}
The \emphd{branch selection problem} is $(\trees,\bairespace,\branch)$, where $\branch=\{(T,x):\ x\in[T]\}$. Note that $\branch$ is a closed subset of $\trees\times\bairespace$ and $\IF=\proj_1(\branch)$.
\end{example}

Next, we list basic facts about Borel codes, trees, and ranks. Fact~\ref{f.Borel_codes} is proved in the Appendix.

\begin{restatable}{fact}{coding}\label{f.Borel_codes}
For any standard Borel spaces $X$ and $Y$ there is a coanalytic set
$\bcode(X\to Y)\subseteq\bairespace$ that codes all Borel maps $X\to Y$ with
the following properties. We denote by $\varphi_p$ the Borel map coded by $p$, suppressing $X$ and $Y$ in the notation when they are understood.
\begin{enumerate}
    \item There is an analytic relation
    $\eval\subseteq\bairespace\times X\times Y$ such that for every
    $p\in\bcode(X\to Y)$
    \[
    \eval(p,x,y)\iff y=\varphi_p(x).
    \]
    \item For every standard Borel space $Z$, a map $h\colon Z\times X\to Y$
    is Borel $\iff$ there is a Borel map
    $g\colon Z\to\bcode(X\to Y)$ such that
    $\varphi_{g(z)}(x)=h(z,x)$ for all $(z,x)\in Z\times X$.
\end{enumerate}
\end{restatable}

\begin{fact}\label{f.rank_hom}
For any $T,S\in\trees$, we have $\rho(T)\leq \rho(S)\iff$ there is a homomorphism from $T$ to $S$.
\end{fact}

\begin{proof}
If $S\in\IF$, then every tree admits a homomorphism to $S$ by mapping everything to initial segments of a single infinite branch. Otherwise, we refer to \cite[Proposition~2.9]{KechrisDST}.
\end{proof}

\begin{fact}\label{f.rank_Borel}
For any $\alpha<\omega_1$ and $s\in\nat^{<\nat}$ the set $B^\alpha_s=\{T:\ \rho_T(s)\leq \alpha\}$ is Borel in $\trees$.
\end{fact}

\begin{proof}
$\displaystyle B^0_s=\{T:\ \forall n\in\nat\ (s^\smallfrown n\notin T)\}\quad\text{and}\quad B^\alpha_s=\bigcap_{n\in\nat}\bigcup_{\eta<\alpha} B^\eta_{s^\smallfrown n}\quad\text{for }0<\alpha<\omega_1.$
\end{proof}

\begin{fact}\label{f.thom}
The set $\thom=\{(T,S,h):\ h\colon T\homto S\}$ is closed in $\trees\times\trees\times \left(\nat^{<\nat}\right)^{\nat^{<\nat}}$.
\end{fact}

\begin{proof}
Note that $(T,S,h)\in\thom\iff$
\[\forall t,s\in\nat^{<\nat}\ [((t\in T\text{ and }h(t)=s)\implies s\in S)\text{ and }((t\in T\text{ and }s\subsetneq t)\implies h(s)\subsetneq h(t))].\]
\end{proof}

The following two lemmas are crucial to the proof of the main theorem.

\begin{lemma}\label{l.Borel_tree_map}
For every $T\in\WF$ there is a Borel map $\theta\colon\trees\to \left(\nat^{<\nat}\right)^{\nat^{<\nat}}$, $S\mapsto h_S$ such that $h_S\colon T\homto S$ whenever $\rho(T)\leq \rho(S)$.
\end{lemma}

Lemma~\ref{l.Borel_tree_map} follows from the proof of \cite[Proposition~2.9]{KechrisDST}. We give a proof for completeness.

\begin{proof}
First, note that $\{T:\ \rho(T)=\alpha\}$ is Borel in $\trees$ for every $\alpha<\omega_1$ by Fact~\ref{f.rank_Borel}. Fix any $T\in\WF$, and let $\alpha=\rho(T)$. If $\alpha=0$, that is, $T=\emptyset$, then any Borel map works as $\theta$. Assume $\alpha>0$. We define $\theta$ on the Borel set $\{S:\ \rho(S)<\alpha\}$ arbitrarily. Now let $S\in\trees^{\geq\alpha}\overset{\text{def}}{=}\{R\in\trees:\ \rho(R)\geq\alpha\}$.

We will construct $h_S$ recursively so that $\rho_S(h_S(t))\geq \rho_T(t)$ for all $t\in T$. Let $h_S(\emptyset)=\emptyset$, noting that $\rho(T)\leq\rho(S)\implies \rho_T(\emptyset)\leq\rho_S(\emptyset)$. Assume that $h_S(t)$ has been defined. For every $a\in\nat$ with $t^\smallfrown a\in T$, there is $b\in\nat$ such that
\begin{equation}\label{eq.rank}
h_S(t)^\smallfrown b\in S\quad\text{ and }\quad\rho_T(t^\smallfrown a)\leq \rho_S(h_S(t)^\smallfrown b)
\end{equation} since otherwise we would have $\rho_T(t)>\rho_S(h_S(t))$. Let $h_S(t^\smallfrown a)=h_S(t)^\smallfrown b$ with $b$ least such that (\ref{eq.rank})~holds. Let $h_S(t)=\emptyset$ if $t\notin T$. Then $h_S\colon T\homto S$ is clear from the definition. It remains to verify that $\theta$ is Borel on $\trees^{\geq\alpha}$.

We prove by induction on $|t|$ that sets of the form $B_{t,s}=\{S\in\trees^{\geq\alpha}:\ h_S(t)=s\}$ with $t,s\in\nat^{<\nat}$ are Borel. It is clear if $t=\emptyset$ or $t\notin T$. For $t,s\in\nat^{<\nat}$ and $a,b\in\nat$ with $t^\smallfrown a\in T$, we have that
\[B_{t^\smallfrown a,s^\smallfrown b}=B_{t,s}\cap\{S:\ s^\smallfrown b\in S\text{ and }\rho_S(s^\smallfrown b)\geq \rho_T(t^\smallfrown a)\text{ and }\forall c<b\ (s^\smallfrown c\notin S\text{ or }\rho_S(s^\smallfrown c)< \rho_T(t^\smallfrown a))\}.\]
This is Borel by the inductive hypothesis and Fact~\ref{f.rank_Borel}. 
\end{proof}

\begin{lemma}[Fixed-point lemma]\label{l.cont_tree}
For any closed set $C\subseteq \bairespace\times \trees \times\, \bairespace$ there is a continuous map $T\colon \bairespace\to\trees$ such that $[T(x)]=C_{x,T(x)}=\{y\in\bairespace:\ (x,T(x),y)\in C\}$ for all $x\in \bairespace$.
\end{lemma}

This lemma is a consequence of Kleene's recursion theorem, see \cite[Theorem~35.26]{KechrisDST}. We include a direct proof via the Banach fixed-point theorem. The map $T$ can also be constructed by defining $T(x)$ one vertex at a time.

\begin{proof}
Fix an enumeration $(s_i)_{i\in\nat}$ of $\nat^{<\nat}$ so that $|s_i|\leq i$ for all $i$ and the usual ultrametric on $\trees$:
\[
\delta(T,S)=
\begin{cases}
0 & \text{ if } T=S,\\
\frac{1}{2^n} & \text{ if } n=\min\{i\in\nat:\ s_i\in T\centernot\iff s_i\in S\}.
\end{cases}
\]
Denote by $B(T,r)$ the closed ball of radius $r>0$ centered at $T\in\trees$.
In fact, every such ball is clopen.
Define $\Psi\colon\bairespace\times\trees\to\trees$ by
\[s\in\Psi(x,T)\iff C\cap
\Bigl(N_{x|_{|s|}}\times B\Bigl(T,2^{-|s|}\Bigr)\times N_s\Bigr)
\neq\emptyset.\]
Clearly, $\Psi$ maps to $\trees$ and it is continuous.
Note that $[\Psi(x,T)]=C_{x,T}$ for all
$(x,T)\in\bairespace\times\trees$ since
\[
\begin{gathered}
y\in[\Psi(x,T)]\iff
\forall n\in\nat\ (y|_n\in\Psi(x,T))\iff\\
\forall n\in\nat\
\Bigl(C\cap\bigl(N_{x|_n}\times B(T,2^{-n})\times N_{y|_n}\bigr)
\neq\emptyset\Bigr)\iff (x,T,y)\in C,
\end{gathered}
\]
where the last equivalence holds because $C$ is closed.
Also, the section maps $\Psi_x$ are $\frac{1}{2}$-Lipschitz:
\[
\begin{gathered}
\delta(T,S)=\tfrac{1}{2^n}\implies
\forall i\leq n\
\Bigl(B\Bigl(T,2^{-|s_i|}\Bigr)=B\Bigl(S,2^{-|s_i|}\Bigr)\Bigr)\implies\\
\forall i\leq n\ \bigl(s_i\in\Psi(x,T)\iff s_i\in\Psi(x,S)\bigr)
\implies \delta(\Psi(x,T),\Psi(x,S))\leq\tfrac{1}{2^{n+1}}.
\end{gathered}
\]
Thus, by the Banach fixed-point theorem, for every $x\in\bairespace$
there is a unique $T(x)\in\trees$ such that $\Psi(x,T(x))=T(x)$.
It remains to check that $x\mapsto T(x)$ is continuous.
Indeed, starting with any continuous map
$T_0\colon\bairespace\to\trees$, say a constant one,
the sequence $(T_n)$ of continuous maps defined by
$T_n(x)=\Psi(x,T_{n-1}(x))$ for $n\geq 1$ converges uniformly
to $T$ by the $\frac{1}{2}$-Lipschitzness of every $\Psi_x$.
\end{proof}

\section{The main theorem}\label{s.main_theorem}

\begin{highlightbox}
\begin{theorem}\label{t.main}
Let $(\instances,\solutions,P)$ be a coanalytic selection problem and $Q\subseteq P$ any subset. \ep{Think of $Q$ as a harder problem.} Assume that:
\begin{enumerate}
    \item[(A)] There is a Borel family of instances $F\colon \trees\to\instances$ such that
    \begin{itemize}
        \item[(i)] $T\in\IF\implies F(T)\in\proj_1(Q)$ and
        \item[(ii)] $T\in\WF\implies F(T)\notin\proj_1(P)$.
    \end{itemize}
    \item[(B)] There is a Borel family of \ep{witness} solutions $W\colon \branch\to\solutions$ such that $W(T,x)$ is a $Q$-solution to $F(T)$ for all $(T,x)\in\branch$.
\end{enumerate}
Then distinguishing between $Q$-solvability and non-$P$-solvability of Borel families of instances is $\bs^1_2$-hard, that is, for every $\bs^1_2$ set $A\subseteq\bairespace$ there is a Borel family $f\colon \bairespace\times\bairespace\to\instances$ such that
\begin{enumerate}
    \item $a\in A\implies f_a$ admits a $Q$-solution,
    \item $a\notin A\implies f_a$ admits no $P$-solution.
\end{enumerate}
\end{theorem}
\end{highlightbox}

\begin{tikzpicture}[
  x=1cm, y=1cm,
  font=\normalsize,
  line cap=round, line join=round,
  frame/.style={draw=black, line width=0.7pt},
  region/.style={draw=black, line width=0.8pt},
  pgroup/.style={fill=black!18},
  qgroup/.style={fill=black!6},
  guide/.style={draw=black!50, line width=0.45pt,
                dash pattern=on 2.2pt off 2.2pt},
  ambient/.style={draw=black!65, line width=0.55pt,
                  dash pattern=on 4pt off 3pt},
  map/.style={draw=black, line width=0.85pt,
              -{Stealth[length=2.3mm,width=1.55mm]}},
  marked/.style={draw=black, line width=1.5pt},
  every node/.style={inner sep=2pt}
]

\draw[frame] (0,0) rectangle (4.2,3.2);
\draw[guide] (0.85,1.58) -- (0.85,0);
\draw[guide] (3.35,1.73) -- (3.35,0);
\path[region,qgroup]
  (0.85,1.58)
  .. controls (0.85,2.04) and (1.25,2.25) .. (1.72,2.20)
  .. controls (2.02,2.16) and (2.16,2.03) .. (2.46,2.10)
  .. controls (2.78,2.18) and (3.35,2.29) .. (3.35,1.73)
  .. controls (3.35,1.35) and (3.00,0.93) .. (2.59,0.95)
  .. controls (2.20,0.97) and (2.12,1.17) .. (1.80,1.13)
  .. controls (1.39,1.07) and (0.85,1.06) .. (0.85,1.58)
  -- cycle;
\node at (2.1,1.6) {$\branch$};
\draw[marked] (0.85,0) -- (3.35,0);
\draw[frame] (0.85,-0.055) -- (0.85,0.055);
\draw[frame] (3.35,-0.055) -- (3.35,0.055);
\node[above] at (2.1,0.08) {$\IF$};
\node[left]  at (-0.16,1.6) {$\bairespace$};
\node[below] at (2.1,-0.18) {$\trees$};

\draw[ambient]
  (8.4,3.2) -- (8.4,3.75) -- (13.15,3.75)
  -- (13.15,0) -- (12.6,0);
\draw[frame] (8.4,0) rectangle (12.6,3.2);
\path[region,pgroup]
  (9.25,1.50)
  .. controls (9.25,1.95) and (9.64,2.24) .. (10.08,2.19)
  .. controls (10.43,2.15) and (10.59,2.00) .. (10.88,2.08)
  .. controls (11.20,2.17) and (11.75,2.29) .. (11.75,1.77)
  .. controls (11.75,1.36) and (11.52,1.05) .. (11.13,1.01)
  .. controls (10.76,0.97) and (10.55,1.12) .. (10.23,1.08)
  .. controls (9.78,1.02) and (9.25,1.04) .. (9.25,1.50)
  -- cycle;
\draw[guide] (9.25,1.50) -- (9.25,0);
\draw[guide] (11.75,1.77) -- (11.75,0);
\draw[guide] (9.62,1.55) -- (9.62,0);
\draw[guide] (11.28,1.59) -- (11.28,0);
\path[region,qgroup]
  (9.62,1.55)
  .. controls (9.62,1.80) and (9.94,1.94) .. (10.21,1.88)
  .. controls (10.44,1.83) and (10.56,1.96) .. (10.82,1.91)
  .. controls (11.07,1.86) and (11.28,1.79) .. (11.28,1.59)
  .. controls (11.28,1.34) and (11.00,1.21) .. (10.77,1.28)
  .. controls (10.55,1.34) and (10.37,1.40) .. (10.15,1.33)
  .. controls (9.91,1.25) and (9.62,1.29) .. (9.62,1.55)
  -- cycle;
\node at (10.45,1.6) {$Q$};
\node at (11.49,1.6) {$P$};
\node[left]  at (8.24,1.6) {$\solutions$};
\node[below] at (10.5,-0.18) {$\instances$};
\node[left]  at (8.24,3.75) {$Y$};
\node[below] at (13.15,-0.18) {$X$};

\draw[frame] (4.2,-4.65) rectangle (8.4,-1.45);
\draw[draw=black!65,line width=0.65pt]
  (6.75,-4.65) -- (6.75,-1.45);
\draw[marked] (4.95,-4.65) -- (7.65,-4.65);
\draw[frame] (4.95,-4.705) -- (4.95,-4.595);
\draw[frame] (7.65,-4.705) -- (7.65,-4.595);
\fill (6.75,-4.65) circle [radius=1.25pt];
\node[above] at (5.65,-4.57) {$A$};
\node[below] at (6.75,-4.72) {$a$};
\node[left]  at (4.04,-3.05) {$\bairespace$};
\node[below] at (6.3,-5.16) {$\bairespace$};

\draw[map]
  (2.68,1.67) .. controls (4.65,2.72) and (6.55,2.72) .. (8.22,2.43)
  node[pos=0.55,above=4pt] {$W$};
\draw[map]
  (4.04,-0.24) .. controls (5.2,-0.8) and (6.95,-0.8) .. (8.22,-0.24)
  node[pos=0.52,above=3pt] {$F$};
\draw[map]
  (7.9,-2.42) .. controls (8.56,-1.91) and (8.94,-1.08) .. (9.02,-0.25)
  node[pos=0.47,right=4pt] {$f$};

\end{tikzpicture}

\medskip

\noindent\emphd{Remarks.} Regardless of (A) and (B), if $P\subseteq\instances\times\solutions$ is coanalytic and $f\colon \bairespace\times\bairespace\to\instances$ is Borel, then $A_f=\{a\in\bairespace:\ f_a\text{ admits a }P\text{-solution}\}$ is $\bs^1_2$ by
\[a\in A_f\iff \exists c\in\bcode(\bairespace\to Y)\ \forall p\in\bairespace\ \forall y\in Y\ (\eval(c,p,y)\implies (f(a,p),y)\in P),\]
where $Y\supseteq \solutions$ is the ambient standard Borel space of $\solutions$, and $\eval$ is from Fact~\ref{f.Borel_codes} (1).

Also note that taking $(\instances,\solutions,P)=(\trees,\bairespace,\branch)$, $F=\identity_{\trees}$, and $W(T,x)=x$ for all $(T,x)\in\branch$, recovers that branch selection itself is a $\bs^1_2$-complete problem for Borel families of trees, which was essentially proved in \cite[Lemma~5.3]{AK_00}.

Conditions (A) and (B) can be viewed as a Borel analogue of
Levin reductions (in the sense of
\cite[Section~4.12.4, Exercise~16]{Goldreich2001})
in the setting of promise problems \cite[Section~1.1]{Goldreich2006}.

\begin{proof}[Proof of Theorem~\ref{t.main}]

Let $A\subseteq\bairespace$ be $\bs^1_2$ and $G\subseteq\bairespace\times\bairespace$ be coanalytic so that $A=\proj_1(G)$.
Every individual instance $f(a,p)$ in our construction will admit a $Q$-solution. The distinction between $a\in A$ and $a\notin A$ will concern whether solutions can be chosen in a Borel way as $p$ varies.
Let
\[E_P=\{(T,x)\in\trees\times \bairespace:\ x\in\bcode(\bairespace\to Y)\text{ and }(F(T),\varphi_x(x))\in P\}.\]
The set $E_P$ is coanalytic since
\begin{itemize}
    \item $\bcode(\bairespace\to Y)$ is coanalytic in $\bairespace$,
    \item $P$ is coanalytic in $\instances\times\solutions$,
    \item $F\colon \trees\to\instances$ is Borel,
    \item $(F(T),\varphi_x(x))\in P\iff\forall y\in Y\ (\eval(x,x,y)\implies (F(T),y)\in P) $.
\end{itemize}

Let $S\colon \trees\times \bairespace\to\trees$ and $R\colon \bairespace\times\bairespace\to\trees$ be continuous reductions of $E_P$ and $G$ to $\WF$ respectively. Let
\[C=\{(a,p,T,\sigma(b,h)):\ h\colon R(a,b)\homto S(T,p)\},\]
where $\sigma\colon \bairespace\times\left(\nat^{<\nat}\right)^{\nat^{<\nat}}\to\bairespace$ is a fixed homeomorphism.

\begin{claim}\label{claim.C_is_closed}
The set $C$ is closed in $\bairespace\times\bairespace\times\trees\times\bairespace$.
\end{claim}

\begin{claimproof}
The set $C$ is the preimage of the closed set $\thom$ from Fact~\ref{f.thom} under the continuous map $(a,p,
T,y)\mapsto (R(a,\sigma^{-1}_0(y)),S(T,p),\sigma^{-1}_1(y))$, where $\sigma^{-1}_0$ and $\sigma^{-1}_1$ are the components of $\sigma^{-1}$.
\end{claimproof}

By Lemma~\ref{l.cont_tree}, let $T\colon \bairespace\times\bairespace\to \trees$ be a continuous map such that for all $(a,p)\in\bairespace\times\bairespace$
\begin{equation}\label{eq.cont_tree}
[T(a,p)]=C_{a,p,T(a,p)}\overset{\text{def}}{=}\{\sigma(b,h):\ h\colon R(a,b)\homto S(T(a,p),p)\}.
\end{equation}

\begin{tikzpicture}[
  x=1cm, y=1cm,
  font=\normalsize,
  line cap=round, line join=round,
  frame/.style={draw=black, line width=0.7pt},
  region/.style={draw=black, line width=0.8pt},
  pgroup/.style={fill=black!18},
  qgroup/.style={fill=black!6},
  guide/.style={draw=black!50, line width=0.45pt,
                dash pattern=on 2.2pt off 2.2pt},
  ambient/.style={draw=black!65, line width=0.55pt,
                  dash pattern=on 4pt off 3pt},
  map/.style={draw=black, line width=0.85pt,
              -{Stealth[length=2.3mm,width=1.55mm]}},
  marked/.style={draw=black, line width=1.5pt},
  every node/.style={inner sep=2pt}
]

\def\proofBranchBlob{
  (0.85,1.58)
  .. controls (0.85,2.04) and (1.25,2.25) .. (1.72,2.20)
  .. controls (2.02,2.16) and (2.16,2.03) .. (2.46,2.10)
  .. controls (2.78,2.18) and (3.35,2.29) .. (3.35,1.73)
  .. controls (3.35,1.35) and (3.00,0.93) .. (2.59,0.95)
  .. controls (2.20,0.97) and (2.12,1.17) .. (1.80,1.13)
  .. controls (1.39,1.07) and (0.85,1.06) .. (0.85,1.58)
  -- cycle
}
\def\proofEPBlob{
  (0.85,1.00)
  .. controls (0.85,1.28) and (1.23,1.49) .. (1.67,1.43)
  .. controls (2.00,1.39) and (2.16,1.51) .. (2.49,1.46)
  .. controls (2.87,1.40) and (3.35,1.45) .. (3.35,1.06)
  .. controls (3.35,0.78) and (3.02,0.52) .. (2.65,0.58)
  .. controls (2.29,0.64) and (2.15,0.56) .. (1.78,0.60)
  .. controls (1.32,0.65) and (0.85,0.62) .. (0.85,1.00)
  -- cycle
}

\draw[frame] (0,0) rectangle (4.2,3.2);
\draw[guide] (0.85,1.58) -- (0.85,0);
\draw[guide] (3.35,1.73) -- (3.35,0);
\path[qgroup] \proofBranchBlob;
\path[pgroup] \proofEPBlob;
\draw[region] \proofBranchBlob;
\draw[region] \proofEPBlob;
\node at (2.1,1.67) {$\branch$};
\node at (2.1,0.82) {$E_P$};
\draw[marked] (0.85,0) -- (3.35,0);
\draw[frame] (0.85,-0.055) -- (0.85,0.055);
\draw[frame] (3.35,-0.055) -- (3.35,0.055);
\fill (1.75,0) circle [radius=1.25pt];
\node[above] at (2.65,0.08) {$\IF$};
\node[left]  at (-0.16,1.6) {$\bairespace$};
\node[below] at (2.1,-0.18) {$\trees$};

\draw[ambient]
  (8.4,3.2) -- (8.4,3.75) -- (13.15,3.75)
  -- (13.15,0) -- (12.6,0);
\draw[frame] (8.4,0) rectangle (12.6,3.2);
\path[region,pgroup]
  (9.25,1.50)
  .. controls (9.25,1.95) and (9.64,2.24) .. (10.08,2.19)
  .. controls (10.43,2.15) and (10.59,2.00) .. (10.88,2.08)
  .. controls (11.20,2.17) and (11.75,2.29) .. (11.75,1.77)
  .. controls (11.75,1.36) and (11.52,1.05) .. (11.13,1.01)
  .. controls (10.76,0.97) and (10.55,1.12) .. (10.23,1.08)
  .. controls (9.78,1.02) and (9.25,1.04) .. (9.25,1.50)
  -- cycle;
\draw[guide] (9.25,1.50) -- (9.25,0);
\draw[guide] (11.75,1.77) -- (11.75,0);
\draw[guide] (9.62,1.55) -- (9.62,0);
\draw[guide] (11.28,1.59) -- (11.28,0);
\path[region,qgroup]
  (9.62,1.55)
  .. controls (9.62,1.80) and (9.94,1.94) .. (10.21,1.88)
  .. controls (10.44,1.83) and (10.56,1.96) .. (10.82,1.91)
  .. controls (11.07,1.86) and (11.28,1.79) .. (11.28,1.59)
  .. controls (11.28,1.34) and (11.00,1.21) .. (10.77,1.28)
  .. controls (10.55,1.34) and (10.37,1.40) .. (10.15,1.33)
  .. controls (9.91,1.25) and (9.62,1.29) .. (9.62,1.55)
  -- cycle;
\node at (10.45,1.6) {$Q$};
\node at (11.49,1.6) {$P$};
\node[left]  at (8.24,1.6) {$\solutions$};
\node[below] at (10.5,-0.18) {$\instances$};
\node[left]  at (8.24,3.75) {$Y$};
\node[below] at (13.15,-0.18) {$X$};

\draw[frame] (0,-5.25) rectangle (4.2,-2.05);
\draw[draw=black!65,line width=0.65pt]
  (2.55,-5.25) -- (2.55,-2.05);
\draw[marked] (0.75,-5.25) -- (3.45,-5.25);
\draw[frame] (0.75,-5.305) -- (0.75,-5.195);
\draw[frame] (3.45,-5.305) -- (3.45,-5.195);
\fill (2.55,-5.25) circle [radius=1.25pt];
\node[above] at (1.45,-5.17) {$A$};
\node[below] at (2.55,-5.32) {$a$};
\node[left]  at (-0.16,-3.65) {$\bairespace$};
\node[below] at (2.1,-5.76) {$\bairespace$};

\begin{scope}[shift={(5.05,-5.25)}]
  \draw[frame] (0,0) rectangle (4.2,3.2);
  \draw[guide] (0.75,1.58) -- (0.75,0);
  \draw[guide] (3.45,1.73) -- (3.45,0);
  \path[region,pgroup]
    (0.75,1.58)
    .. controls (0.75,2.04) and (1.19,2.25) .. (1.70,2.20)
    .. controls (2.02,2.16) and (2.17,2.03) .. (2.49,2.10)
    .. controls (2.83,2.18) and (3.45,2.29) .. (3.45,1.73)
    .. controls (3.45,1.35) and (3.07,0.93) .. (2.63,0.95)
    .. controls (2.21,0.97) and (2.12,1.17) .. (1.78,1.13)
    .. controls (1.34,1.07) and (0.75,1.06) .. (0.75,1.58)
    -- cycle;
  \node at (2.1,1.6) {$G$};
  \draw[marked] (0.75,0) -- (3.45,0);
  \draw[frame] (0.75,-0.055) -- (0.75,0.055);
  \draw[frame] (3.45,-0.055) -- (3.45,0.055);
  \node[above] at (2.1,0.08) {$A$};
  \node[left]  at (-0.16,1.6) {$\bairespace$};
  \node[below] at (2.1,-0.51) {$\bairespace$};
\end{scope}

\path[region,fill=white]
  (9.80,-2.30)
  .. controls (9.80,-1.56) and (10.18,-1.12) .. (10.90,-1.12)
  .. controls (11.60,-1.12) and (12.10,-1.40) .. (12.10,-2.18)
  .. controls (12.10,-2.70) and (12.28,-3.38) .. (11.88,-3.75)
  .. controls (11.52,-4.10) and (10.80,-3.83) .. (10.36,-3.44)
  .. controls (9.99,-3.11) and (9.80,-2.86) .. (9.80,-2.30)
  -- cycle;
\path[region,pgroup]
  (10.18,-2.15)
  .. controls (10.18,-1.76) and (10.43,-1.50) .. (10.82,-1.53)
  .. controls (11.23,-1.56) and (11.46,-1.80) .. (11.48,-2.14)
  .. controls (11.50,-2.53) and (11.25,-2.76) .. (10.86,-2.73)
  .. controls (10.45,-2.70) and (10.18,-2.55) .. (10.18,-2.15)
  -- cycle;
\node at (10.83,-2.13) {$\WF$};
\node[right] at (12.12,-1.65) {$\trees$};

\draw[map]
  (2.68,1.67) .. controls (4.65,2.72) and (6.55,2.72) .. (8.22,2.43)
  node[pos=0.55,above=4pt] {$W$};
\draw[map]
  (4.04,-0.24) .. controls (5.2,-0.8) and (6.95,-0.8) .. (8.22,-0.24)
  node[pos=0.52,above=3pt] {$F$};

\draw[map]
  (1.05,-2.35) .. controls (1.03,-1.35) and (1.43,-0.70) .. (1.70,-0.14)
  node[pos=0.48,left=4pt] {$T$};
\draw[map]
  (3.72,0.28) .. controls (3.45,-1.65) and (7.30,-2.05) .. (9.75,-1.70)
  node[pos=0.61,above=4pt] {$S$};
\draw[map]
  (8.78,-3.25) .. controls (9.13,-3.10) and (9.45,-2.87) .. (9.65,-2.55)
  node[pos=0.48,below right=2pt] {$R$};

\end{tikzpicture}

\medskip

We will prove that $f\overset{\text{def}}{=}F\circ T\colon \bairespace\times \bairespace\to \instances$ has the properties stated in the theorem.

\begin{claim}\label{claim.range_of_T}
$\range(T)\subseteq\IF$.
\end{claim} 

\begin{claimproof}
For a contradiction, fix $(a,p)\in\bairespace\times \bairespace$ such that $T(a,p)\in\WF$. Then $F(T(a,p))\notin\proj_1(P)$ by part (ii) of assumption (A). In particular, $(T(a,p),p)\notin E_P$ and $S(T(a,p),p)\in\IF$. Then for any $b\in\bairespace$ there is a homomorphism $R(a,b)\to S(T(a,p),p)$. Hence $C_{a,p,T(a,p)}\neq\emptyset$. Thus, by (\ref{eq.cont_tree}), $[T(a,p)]\neq\emptyset$, a contradiction.
\end{claimproof}

(1) Fix any $a\in A$. Pick $b_0\in\bairespace$ so that $\rho(R(a,b_0))$ is minimal. Note that $R(a,b_0)\in\WF$. Let $p\in\bairespace$ be arbitrary. By Claim~\ref{claim.range_of_T} and (\ref{eq.cont_tree}), there are $b\in\bairespace$ and $h\colon \nat^{<\nat}\to\nat^{<\nat}$ such that $h\colon R(a,b)\homto S(T(a,p),p)$. Thus, by the minimality of $\rho(R(a,b_0))$ and Fact~\ref{f.rank_hom},
\begin{equation}\label{eq.b_0_works}
\exists\ h\colon\nat^{<\nat}\to\nat^{<\nat}\text{ such that }h\colon R(a,b_0)\homto S(T(a,p),p).
\end{equation}

Let $\theta$ be given by Lemma~\ref{l.Borel_tree_map} for the tree $R(a,b_0)$. We define $g\colon \bairespace\to \solutions$ by letting
\[h_p=\theta(S(T(a,p),p)),\qquad x_p=\sigma(b_0,h_p),\qquad\text{and}\qquad g(p)=W(T(a,p),x_p),\]
so $g$ is Borel as a composition of Borel maps.

\emphd{How and why it works:} Given $p$, if we can produce a branch of $T(a,p)$ in a Borel way, then $W$ turns it into a $Q$-solution to $f(a,p)$ by assumption (B). Branches of $T(a,p)$ are of the form $\sigma(b,h)$ with $b\in\bairespace$ and $h\colon R(a,b)\homto S(T(a,p),p)$. Now (\ref{eq.b_0_works}) tells us that there is \emph{some} $h$ that works with $b_0$, and then $\theta$ produces one in a Borel way by Lemma~\ref{l.Borel_tree_map}.

(2) \emphd{Diagonalization.} Fix any $a\notin A$. Suppose that $p_0\in\bcode(\bairespace\to Y)$ is such that $\varphi_{p_0}$ is a solution to $f_a$. In particular, $(F(T(a,p_0)),\varphi_{p_0}(p_0))=(f_a(p_0),\varphi_{p_0}(p_0))\in P$, thus $(T(a,p_0),p_0)\in E_P$. Then $S(T(a,p_0),p_0)\in\WF$. On the other hand, for all $b\in\bairespace$, we have $(a,b)\notin G$ and therefore $R(a,b)\in\IF$. By Fact~\ref{f.rank_hom}, this means that $C_{a,p_0,T(a,p_0)}=\emptyset$, contradicting Claim~\ref{claim.range_of_T} by (\ref{eq.cont_tree}).
\end{proof}

\section{Application to vertex colorings}\label{s.shift_graph}


A \emphd{Borel graph} $\calg$ is a pair $(X,E)$, where
\begin{itemize}
    \item the \emphd{vertex set} $X$ is a standard Borel space,
    \item the \emphd{edge set} $E\subseteq X^2$ is an irreflexive symmetric Borel binary relation.
\end{itemize}
We write $V(\calg)$ for the vertex set and $E(\calg)$ for the edge set when convenient.

A \emphd{proper Borel vertex coloring} of a Borel graph $\calg$ is a Borel homomorphism $\calg\to\calk_Y$ to the complete graph $\calk_Y$ on a standard Borel space $Y$. The \emphd{Borel chromatic number} of $\calg$ is
\[\chi_B(\calg)=\min\{|Y|:\ Y\text{ is a standard Borel space and }\calg\text{ admits a Borel homomorphism to }\calk_Y\}.\]
Let $\ramsey$ denote the set of all infinite subsets of $\nat$, which inherits a Polish topology from $\bairespace$ via the identification of infinite subsets of $\nat$ with their increasing enumerations. The \emphd{shift} is $S\colon \ramsey\to\ramsey$, $S(x)=x\setminus\{\min x\}$. The \emphd{shift graph} $\calg_S$ on $\ramsey$ is defined by $(x,y)\in E(\calg_S)\iff (y=S(x)\text{ or }x=S(y))$. It is well-known that $\chi_B(\calg_S)=\aleph_0$, see \cite{KST}.

Informally, Todor\v{c}evi\'c and Vidnyánszky \cite{TV_2021} proved that the class of all Borel graphs of finite Borel chromatic number does not admit a simple characterization. We will make this more precise later. Specifically, they proved that there is \emphd{no} countable family $(\cala_i)_{i\in I}$ of Borel graphs such that for every Borel graph $\calg$
\begin{equation}\label{eq.countable_basis}
\chi_B(\calg)\geq\aleph_0\iff \forall i\in I\ (\cala_i\text{ admits a Borel homomorphism to }\calg).
\end{equation}

We will recover their result from Theorem~\ref{t.main} and explain the ideas in the language of Section~\ref{s.prelim}.

\begin{theorem}\label{t.shift_coloring}
For every $\bs^1_2$ set $A\subseteq\bairespace$ there is a Borel graph $\calh$ on $\bairespace\times\bairespace\times\ramsey$ such that:
\begin{itemize}
    \item[(a)] There are no edges between distinct vertical sections, that is, $((a,p,x),(a',p',x'))\notin E(\calh)$ if $(a,p)\neq (a',p')$.
    \item[(b)] For the section graphs $\calh_a$ on $\bairespace\times\ramsey$ defined by
    \[((p,x),(p',x'))\in E(\calh_a)\iff ((a,p,x),(a,p',x'))\in E(\calh),\]
    we have $a\in A\iff \chi_B(\calh_a)\leq 3\iff \chi_B(\calh_a)<\aleph_0$, which shows that distinguishing between Borel-$3$-colorability and non-Borel-finite-colorability is $\bs^1_2$-hard.
\end{itemize}
\end{theorem}

This disproves any characterization of the form (\ref{eq.countable_basis}): that would give $\chi_B(\calh_a)\geq\aleph_0\iff$
\[\forall i\in I\ \exists q\in BC(V(\cala_i)\to \bairespace\times\ramsey)\ \forall u,v\in V(\cala_i)\ ((u,v)\in E(\cala_i)\implies(\varphi_q(u),\varphi_q(v))\in E(\calh_a)),\]

where $(\varphi_q(u),\varphi_q(v))\in E(\calh_a)$ is a coanalytic condition on $(q,u,v,a)$ since it can be written as
\[\forall z,w\in\bairespace\times\ramsey\ (\eval(q,u,z)\text{ and }\eval(q,v,w)\implies (z,w)\in E(\calh_a)),\]
therefore $\chi_B(\calh_a)\geq\aleph_0$ would be a $\bs^1_2$ condition on $a$, contradicting (b) if $A$ is chosen $\bs^1_2$-complete. The construction also disproves any other characterization that makes Borel finite-colorability less complex than proper $\bs^1_2$ --- the complexity obtained from its definition. This is what we mean by no simple characterization.

To use Theorem~\ref{t.main} for constructing $\calh$, we will define a coanalytic selection problem $(\instances,\solutions,P)$ and a subset $Q\subseteq P$ and prove that they meet the conditions of Theorem~\ref{t.main}.

\newpage
\begin{proof}[Proof of Theorem~\ref{t.shift_coloring}]
\leavevmode

\subsection*{Construction of the selection problem} Let $\instances=\trees$ and let $T\in\trees$ be any tree. It encodes a Borel graph $\calg_T$ on $\ramsey$ as follows. Let
\[X_T=\{x\in\ramsey:\ \forall b\in[T]\ b\nleq x\},\]
where $b\leq x$ is meant coordinatewise, and define $\calg_T$ by $E(\calg_T)=E(\calg_S)\cap X_T^2$. In other words, $\calg_T$ consists of $\calg_S|_{X_T}$ and the points of $\ramsey\setminus X_T$ as isolated vertices.

\begin{claim}\label{claim.X_T}
The set $\{(T,x):\ x\in X_T\}$ is open in $\trees\times \ramsey$. In particular, $X_T$ is open and $\calg_T$ is Borel for every $T\in\trees$.
\end{claim}

\begin{claimproof}
It suffices to show that
\[x\in X_T\iff\exists n\in\nat\ \exists s\in\nat^n\ (s\subseteq x\text{ and }\forall t\in\nat^n\text{ with }t\leq s\ (t\notin T)),\]
where $t\leq s$ is meant coordinatewise. The implication $\impliedby$ is clear. For $\implies$, assume that $T$ and $x$ are such that the right-hand side fails. Then the subtree $T'$ of $T$ consisting of the finite sequences below $x$, that is,
\[T'=\left\{s\in T:\ s\leq x|_{|s|}\right\}\]
is finite-branching and infinite. By Kőnig's Lemma, it has an infinite branch, which witnesses $x\notin X_T$.
\end{claimproof}

Let $\solutions=\bcode(\ramsey\to\nat)$ and write $\varphi_q$ for the Borel map coded by $q\in\bcode(\ramsey\to\nat)$. Let
\[P=\{(T,q)\in\instances\times\solutions:\ \varphi_q\text{ is a proper coloring of }\calg_T\text{ with finite range}\}.\]
Then for any $T\in\instances$ and $q\in\solutions$,
\[(T,q)\in P\iff\exists n\in\nat\ \forall x,x'\in\ramsey\ \forall k\in\nat\ [(\varphi_q(x)=k\implies k<n)\text{ and }\]
\[((x,x')\in E(\calg_T)\implies (\varphi_q(x)\neq k\text{ or } \varphi_q(x')\neq k))].\]
This shows that $P$ is coanalytic since $\varphi_q(x)=k$ is an analytic condition on $(q,x,k)$ by Fact~\ref{f.Borel_codes} (1) and $(x,x')\in E(\calg_T)$ is a Borel one on $(T,x,x')$ by Claim~\ref{claim.X_T} and $E(\calg_T)=E(\calg_S)\cap X_T^2$. Let
\[Q=\{(T,q)\in P:\ \forall x\in\ramsey\ \varphi_q(x)<3\}.\]

\subsection*{Verification of conditions (A) and (B) of Theorem~\ref{t.main}}

\emphd{(A)} The following claim shows that we can take $F$ to be the identity of $\trees$.

\begin{claim}\label{claim.coloring_from_branch}
The following are equivalent for all $T\in\trees=\instances$.
\begin{enumerate}
    \item $T\in\IF$.
    \item $T\in\proj_1(Q)$ (that is, $\calg_T$ admits a proper Borel vertex coloring with $3$ colors).
    \item $T\in\proj_1(P)$ (that is, $\calg_T$ admits a proper Borel vertex coloring with finitely many colors).
\end{enumerate}
\end{claim}

\begin{claimproof}
(2)$\implies$(3) is clear. For (3)$\implies$(1), recall $\chi_B(\calg_S)=\aleph_0$ and observe that
\[T\in\WF\implies X_T=\ramsey\implies \calg_T=\calg_S.\]

(1)$\implies (2)$: Fix any $T\in\IF$ and $b\in[T]$. It suffices to define a $\calg_S$-independent Borel set $B\subseteq X_T$ that is \emphd{forward recurrent}, which means that for every $x\in X_T$ there is $n\in\nat$ such that $S^n(x)\in B$, since then
\[
c_{T,b}(x)=
\begin{cases}
0 & \text{ if } x\in B\cup (\ramsey\setminus X_T),\\
1 & \text{ if }x\in X_T\setminus B\text{ and the least }n\in\nat\text{ with }S^n(x)\in B\text{ is odd},\\
2 & \text{ if }x\in X_T\setminus B\text{ and the least }n\in\nat\text{ with }S^n(x)\in B\text{ is even},
\end{cases}
\]
is a proper Borel vertex coloring of $\calg_T$ with $3$ colors. Let $\ds\hat b(n)=n+\max_{i\leq n} b(i)$ for all $n\in\nat$ and
\[B=\left\{x\in X_T:\ S(x)\notin X_T\text{ or}\left(S^2(x)\in X_T\text{ and }\exists n\in\nat\left(\hat b(n)\leq x(0)<x(1)<\hat b(n+1)\leq x(2)\right)\right)\right\},\]
which is clearly Borel and $\calg_S$-independent since $\hat b$ is strictly increasing. To verify forward recurrence, fix any $x\in X_T$. We may assume that $S^n(x)\in X_T$ for all $n\in\nat$ since otherwise we are done. Let $k$ be such that $b(0)=\hat b(0)\leq S^k(x)(0)$. On the other hand, $S^k(x)(n)<\hat b(n)$ for some $n\in\nat^+$ since $S^k(x)\in X_T$ and $b\leq \hat b$. Thus, for the least such $n$ and for $m=\max\{j:\ S^k(x)(j)<\hat b(n)\}$ we have $\hat b(n-1)\leq S^k(x)(m-1)<S^k(x)(m)<\hat b(n)\leq S^k(x)(m+1)$, and therefore $S^{k+m-1}(x)\in B$.
\end{claimproof}

\emphd{(B)} The coloring defined in the proof of Claim~\ref{claim.coloring_from_branch} is also Borel when viewed as
\[c\colon \branch\times\ramsey\to \nat,\ c(T,b,x)=c_{T,b}(x).\]
Thus, by Fact~\ref{f.Borel_codes} (2), there is a Borel map $W\colon\branch\to\bcode(\ramsey\to\nat)$ that assigns to every $(T,b)\in\branch$ a code of the proper Borel $3$-coloring $c_{T,b}$ of $\calg_T$, which means that $(F(T),W(T,b))=(T,W(T,b))\in Q$ as required.

\subsection*{Construction of $\calh$}

Let $A\subseteq\bairespace$ be any $\bs^1_2$ set and $f\colon \bairespace\times\bairespace\to\instances$ be the associated Borel family given by Theorem~\ref{t.main}. We define the edge set of the graph $\calh$ on $\bairespace\times\bairespace\times\ramsey$ by
\[E(\calh)=\{((a,p,x),(a,p,y)):\ (a,p)\in\bairespace\times\bairespace\text{ and }(x,y)\in E(\calg_{f(a,p)})\},\]
which is Borel by $(x,y)\in E(\calg_{f(a,p)})\iff (x,y)\in E(\calg_S)\cap X_{f(a,p)}^2$ and Claim~\ref{claim.X_T}.

Now (a) is clear. For (b), assume first that $a\in A$. By Theorem~\ref{t.main} (1), let $g\colon \bairespace\to\solutions$ be a $Q$-solution to $f_a$. This means that $\varphi_{g(p)}\colon \ramsey\to \nat$ is a proper Borel vertex coloring of $\calg_{f_a(p)}$ with $\range(\varphi_{g(p)})\subseteq\{0,1,2\}$ for all $p\in\bairespace$, hence $(p,x)\mapsto \varphi_{g(p)}(x)$ is a proper Borel vertex coloring of $\calh_a$ by Fact~\ref{f.Borel_codes} (2) and (a). Now suppose that $a\notin A$ and yet $\chi_B(\calh_a)<\aleph_0$, and fix a proper Borel vertex coloring $d\colon \bairespace\times\ramsey\to\nat$ of $\calh_a$ with $\range(d)$ finite. By Fact~\ref{f.Borel_codes} (2), there is a Borel map $g\colon \bairespace\to\solutions$ that assigns to every $p\in\bairespace$ a code of the section map $d_p$, which is a proper Borel vertex coloring of $\calg_{f_a(p)}$ with finite range. Thus $g$ is a $P$-solution to $f_a$, contradicting Theorem~\ref{t.main}~(2).

\end{proof}

\textbf{AI statement.} Various versions of ChatGPT were used for various tasks. The authors take full responsibility for correctness.

\printbibliography

\appendix

\section{Borel codes}\label{s.Borel_codes}

\coding*

\begin{proof}
\emphd{Borel sets.} We use a standard coding of Borel sets by well-founded trees;
cf.\ \cite[Section~35.B]{KechrisDST}. For a standard Borel space $W$, fix a compatible Polish topology and a
countable basis $(U_k)_{k\in\nat}$ with $U_0=\emptyset$. We will encode Borel sets by some points of
\[
\mathcal C=\trees\times\nat^{\nat^{<\nat}},
\]
which can be identified with a closed subset of $\bairespace$ via a homeomorphism. A pair $c=(T,\ell)\in\mathcal C$
belongs to $\bcode(W)$ if $\emptyset\neq T\in\WF$ and for every $s\in T$ the following hold:
\begin{itemize}
    \item $\ell(s)=0\implies \forall n\in\nat\ (s^\smallfrown n\in T)$,
    \item $\ell(s)=1\implies \forall n\in\nat\ (s^\smallfrown n\in T\iff n=0)$,
    \item $\ell(s)\geq 2\implies \forall n\in\nat\ (s^\smallfrown n\notin T)$. 
\end{itemize} Thus $\bcode(W)$ is coanalytic. By well-founded recursion, define for all $c=(T,\ell)\in\bcode(W)$ and $s\in T$
\[
B^c_s=
\begin{cases}
U_k & \text{ if } \ell(s)=k+2\text{ with }k\in\nat,\\
W\setminus B^c_{s^\smallfrown 0} & \text{ if }\ell(s)=1,\\
\bigcup_{n\in\nat} B^c_{s^\smallfrown n} & \text{ if }\ell(s)=0,
\end{cases}
\]
and let $B_c=B^c_\emptyset$. It is easy to check that $\{B_c:\ c\in BC(W)\}$ is the class of Borel subsets of $W$.

For $c=(T,\ell)\in\mathcal C$ and $w\in W$, call
$a\in 2^{\nat^{<\nat}}$ \emphd{consistent} with $(c,w)$ if $a(s)=0$ for $s\notin T$ and,
for every $s\in T$,
\[
a(s)=
\begin{cases}
\sup_{n\in\nat}a(s^\smallfrown n),&\text{ if }\ell(s)=0,\\
1-a(s^\smallfrown0),&\text{ if }\ell(s)=1,\\
\mathbf1_{U_k}(w),&\text{ if }\ell(s)=k+2\text{ with }k\in\nat,
\end{cases}
\]
where $\mathbf 1_{U_k}$ is the characteristic function of $U_k$.
Consistency is a Borel relation, that is, the set $\{(c,w,a):\ a\text{ is consistent with }(c,w)\}$ is Borel in $\calc\times W\times2^{\nat^{<\nat}}$. For $i\in\{0,1\}$, let
\[M_i=\{(c,w)\in\bairespace\times W:\ c\in\calc\text{ and }\exists a\in2^{\nat^{<\nat}}\text{ consistent with }(c,w)\text{ such that }a(\emptyset)=i\}.\]
Thus $M_0$ and $M_1$ are both analytic in $\bairespace\times W$. For every $c=(T,\ell)\in\bcode(W)$ and $w\in W$, by well-founded induction, there is a unique assignment $a$ consistent with $(c,w)$, and this $a$ satisfies $\forall s\in T\ (a(s)=1\iff w\in B^c_s)$. In particular, $s=\emptyset$ gives
\begin{equation}\label{eq.M_i}
(c,w)\in M_1\iff w\in B_c\iff (c,w)\notin M_0.
\end{equation}

\begin{claim}\label{claim.section_coding}
For every Borel $S\subseteq Z\times W$ with $Z$ standard Borel, there is a Borel map $q\colon Z\to \bcode(W)$ such that $S_z=B_{q(z)}$ for all $z\in Z$.
\end{claim}

\begin{claimproof}
Choose a compatible
Polish topology on $Z$ with countable basis $(V_i)_{i\in\nat}$, and use sets of the form $V_i\times U_j$ as a basis for $Z\times W$ when defining $\bcode(Z\times W)$. Choose $c=(T,\ell)\in\bcode(Z\times W)$ so that $S=B_c$. For every $z\in Z$ define $q(z)=(T,\ell_z)$ by
\[
\ell_z(s)=
\begin{cases}
0 & \text{ if }s\notin T,\\
\ell(s) & \text{ if } s\in T\text{ but it is not a leaf},\\
j+2 & \text{ if }s\text{ is a leaf of }T\text{ and }\ell(s)-2\text{ is the index of }V_i\times U_j\text{ and }z\in V_i,\\
2 & \text{ if }s\text{ is a leaf of }T\text{ and }\ell(s)-2\text{ is the index of }V_i\times U_j\text{ and }z\notin V_i.
\end{cases}
\]
It is clear that $q\colon Z\to\bcode(W)$ is Borel. Note that if $s$ is a leaf of $T$, then for the vertical section of $B^c_s$ at $z$ we have $(B^c_s)_z=B^{q(z)}_s$. Since taking sections
commutes with complements and countable unions, well-founded induction gives
$S_z=(B_c)_z=(B^c_\emptyset)_z=B^{q(z)}_\emptyset=B_{q(z)}$.
\end{claimproof}

\emphd{Borel maps.}
We may assume that $Y$ is a Borel subset of $2^\nat$. A Borel map $f\colon X\to Y$ is coded by a code of the Borel set $\{(x,n)\in X\times\nat:\ f(x)(n)=1\}$. Let $\varphi_c$ be the Borel map coded by $c\in\bcode(X\times\nat)$. Note that in general, $\varphi_c$ maps $X$ to $2^\nat$.

Applying the Borel set coding above
to $W=X\times\nat$, we let 
\[
\eval^*=\left\{(c,x,y)\in \bairespace\times X\times 2^\nat:\ c\in\calc\text{ and }
\forall n\in\nat\ (c,(x,n))\in M_{y(n)}\right\},
\]
which is analytic since $M_0$ and $M_1$ are. Now for every $c\in\bcode(X\times\nat)$, $x\in X$, and $y\in 2^\nat$, we have
\[\varphi_c(x)=y\iff \forall n\in\nat\ (\varphi_c(x)(n)=1\iff y(n)=1)\iff\forall n\in\nat\ ((x,n)\in B_c\iff y(n)=1)\]
\[\iff\forall n\in\nat\ ((c,(x,n))\in M_1\iff y(n)=1)\iff(c,x,y)\in\eval^*,\]
where the last equivalence holds by (\ref{eq.M_i}).
Thus, we can let
\[
\bcode(X\to Y)=
\left\{c\in\bcode(X\times\nat):
\forall x\in X\ \forall y\in 2^\nat\setminus Y\
\lnot\eval^*(c,x,y)\right\}
\]
and $\eval=\eval^*\cap (\bairespace\times X\times Y)$.
Then $\bcode(X\to Y)$ is coanalytic in $\bairespace$, $\eval$ is analytic in $\bairespace\times X\times Y$, and (1) holds.

To prove $\implies$ of~(2) let $h\colon Z\times X\to Y$ be Borel, and consider the Borel set
\[
S=\{(z,(x,n))\in Z\times(X\times\nat):\ h(z,x)(n)=1\}.
\]
Observe that the section $S_z\subseteq X\times\nat$ defines the section map $h_z$ defined by $h_z(x)=h(z,x)$. Thus, the Borel map $g\colon Z\to\bcode(X\times \nat)$ resulting from applying Claim~\ref{claim.section_coding}
to $S$ satisfies $\varphi_{g(z)}=h_z$.

To verify $\impliedby$ let $g\colon Z\to\bcode(X\to Y)$ be Borel such that $h_z=\varphi_{g(z)}$ for all $z\in Z$, and let $A\subseteq Y$ be Borel. Then for every $(z,x)\in Z\times X$
\[
h(z,x)\in A\iff \varphi_{g(z)}(x)\in A\iff \exists y\in A\ \eval(g(z),x,y)\iff\lnot\exists y\in Y\setminus A\ \eval(g(z),x,y),
\]
which shows that $h^{-1}(A)$ is analytic and coanalytic, hence Borel.
\end{proof}

\end{document}